\documentclass[11pt]{article}

\usepackage{amsmath,amsthm,amssymb,mathrsfs}

\usepackage{bm,pifont,xcolor, tikz}

\usetikzlibrary{calc}

\usetikzlibrary{positioning, shapes, calc}

\makeatletter

\newcommand{\Rmnum}[1]{\expandafter\@slowromancap\romannumeral #1@}

\usepackage{enumitem}

\makeatother

\usepackage{booktabs}

\usepackage{enumitem}

\usepackage{geometry}

\usepackage[colorlinks=true,
linkcolor=black,citecolor=black,
urlcolor=black]{hyperref}

\makeatletter

\def\@seccntDot{.}

\def\@seccntformat#1{\csname the#1\endcsname\@seccntDot\hskip 0.5em}

\renewcommand\section{\@startsection{section}{1}{\z@}%
{16\p@ \@plus 4\p@ \@minus 2\p@}%
{8\p@ \@plus 2\p@}%
{\large\bfseries\boldmath}}

\renewcommand\subsection{\@startsection{subsection}{2}{\z@}%
{12\p@ \@plus 3\p@ \@minus 2\p@}%
{5\p@ \@plus 1\p@}%
{\bfseries\boldmath}}

\renewcommand\subsubsection{\@startsection{subsubsection}{3}{\z@}%
{10\p@ \@plus 2\p@ \@minus 1\p@}%
{4\p@ \@plus 1\p@}%
{\bfseries\boldmath}}

\makeatother

\usepackage{microtype}

\theoremstyle{plain}

\newtheorem{theorem}{Theorem}[section]

\newtheorem{lemma}[theorem]{Lemma}

\newtheorem{corollary}{Corollary}[section]

\numberwithin{equation}{section}

\theoremstyle{definition}

\allowdisplaybreaks

\title{\bf The final graph of the $H$-free process}

\author{}
\date{}

\usepackage{array,caption}
\hypersetup{pdftitle={The final graph of the H-free process},pdfsubject={Random graph processes and Ramsey numbers}}
\author{ Changxiang He \footnote{Corresponding author:cxhe@usst.edu.cn}\; 
\footnote{This research is supported by the National Natural Science Foundation of China (Nos. 12271362, 12671416).}\\
{\small  School of Mathematics, Faculty of Basic Sciences, University of Shanghai for Science and Technology,} \\ 
{\small Shanghai 200093, China} }
\DeclareMathOperator{\br}{br}
\newcommand{\Om}{\mathcal E}
\newcommand{\HH}{\mathcal G}
\newcommand{\FF}{\mathcal F}
\newcommand{\E}{\mathbb E}
\newcommand{\ind}{\mathbf 1}
\newcommand{\tm}{t_{\max}}
\newcommand{\pt}{\widetilde p}
\DeclareMathOperator{\aut}{aut}

\renewenvironment{abstract}{%
  \par
  \setlength{\parskip}{4pt}%
  \setlength{\abovedisplayskip}{8pt}%
  \setlength{\belowdisplayskip}{8pt}%
  \setlength{\abovedisplayshortskip}{6pt}%
  \setlength{\belowdisplayshortskip}{8pt}%
  \hyphenpenalty=1000\relax
  \noindent\textbf{\abstractname.} \ignorespaces
}{\par\medskip}

\begin{document}
\maketitle
\vspace{-2.4em}
\setlength{\abovedisplayskip}{6pt plus 2pt minus 2pt}
\setlength{\belowdisplayskip}{6pt plus 2pt minus 2pt}
\setlength{\abovedisplayshortskip}{3pt plus 1pt}
\setlength{\belowdisplayshortskip}{5pt plus 1pt minus 1pt}

\begin{abstract}
Let $H$ be a fixed graph with $v_H$ vertices and $e_H$ edges. The
$H$-free process starts with the empty graph on $n$ vertices and at each
step adds an edge chosen uniformly at random from the missing edges
whose addition would not create a copy of $H$. Let $G$ denote the random
maximal $H$-free graph obtained when no such edge remains. We prove that
if $H$ is strictly $2$-balanced, then with high probability the maximum
degree $\Delta(G)$ and the independence number $\alpha(G)$ satisfy
\[
 \Delta(G)=\Theta_H\left(n^{1-\frac{v_H-2}{e_H-1}}
                   (\log n)^{\frac{1}{e_H-1}}\right)
 \qquad\text{and}\qquad
 \alpha(G)=\Theta_H\left(n^{\frac{v_H-2}{e_H-1}}
                   (\log n)^{\frac{e_H-2}{e_H-1}}\right).
\]
Our upper bound on $\Delta(G)$ confirms a conjecture of   Bohman and Keevash (\textit{Invent. Math.} 181 (2010), 291--336).
Together with their lower bound on the minimum degree, it gives the
stated estimate for $\Delta(G)$ and determines the number of edges
in~$G$ up to a constant factor.
In the same paper, Bohman and Keevash obtained an upper bound on
$\alpha(G)$ for several classes of graphs $H$ and suggested that their
analysis might extend to all strictly $2$-balanced graphs.
We establish this bound in full generality and obtain a matching
lower bound.
As applications, we obtain logarithmic improvements to general lower
bounds for ordinary and bipartite Ramsey numbers involving
\mbox{complete bipartite graphs}.
\end{abstract}


\vspace{-6pt}
\section{Introduction}
For a graph $G$, we denote its order, size, minimum degree, maximum degree
and independence number by $v_G$, $e_G$, $\delta(G)$, $\Delta(G)$ and
$\alpha(G)$, respectively. A graph $H$ with $v_H\ge3$ and $e_H\ge3$ is
\emph{strictly~$2$-balanced} if
$\frac{e_H-1}{v_H-2}>\frac{e_K-1}{v_K-2}$
for every proper subgraph $K$ of $H$ with $v_K\ge3$ (see~\cite{BK,OT}).
In particular, cycles and complete graphs of order at least three are
strictly $2$-balanced.

For a fixed graph $H$, a missing edge is called an \emph{open pair} if
its addition would not create a copy of $H$. The \emph{$H$-free process}
starts with the empty graph on $[n]$ and at each step adds an edge chosen
uniformly at random from the set of open pairs. The process terminates when
no open pair remains. We write $G$ for the resulting maximal $H$-free graph.

In 2010, Bohman and Keevash~\cite{BK} studied the early evolution of
the $H$-free process and drew attention to two questions about the
final graph $G$.
How many edges does $G$ have, and how large an
independent set does it contain? We answer both questions up to constant
factors for every fixed strictly $2$-balanced graph~$H$. For the first,
we prove their stronger maximum degree conjecture~\mbox{\cite[Conjecture~13.1]{BK}}.
For the second, we extend their upper bound on the independence number
to all such graphs and obtain a matching lower bound.

The problem of determining the typical number of edges in $G$ has a
longer history. In 1995, Erd\H{o}s, Suen and Winkler~\cite{ESW} considered
this problem in the more general setting of graph properties preserved
under edge deletion. For the triangle-free process,
they used the inequality $\Delta(G)\le\alpha(G)$ to deduce an upper
bound on the number of edges from one on the independence number. In 2000, Bollob\'as and Riordan~\cite{BR} determined the
typical number of edges up to logarithmic factors for $H=C_4$ and
$H=K_4$. Independently, Osthus and Taraz~\cite{OT} showed that for every
fixed strictly $2$-balanced graph $H$ there are constants $c,C>0$ such
that with high probability
\[
 cn^{1-\frac{v_H-2}{e_H-1}}
 \le \frac{2e_G}{n}
 \le \Delta(G)
 \le Cn^{1-\frac{v_H-2}{e_H-1}}(\log n)^{\frac{1}{\Delta(H)-1}}.
\]

In 2009, Bohman~\cite{B} determined, up to constant factors, the number
of edges, the independence number and hence the maximum degree of the
final graph of the triangle-free process. He also obtained an upper
bound on $\alpha(G)$ for the $K_4$-free process.
A year later, Bohman and Keevash~\cite{BK} improved the lower bound of
Osthus and Taraz on the average degree by a factor of order
$(\log n)^{1/(e_H-1)}$. In fact, they proved the following stronger
result for the minimum degree.

\begin{theorem}\label{thm:min}
\textup{(Bohman and Keevash~\cite{BK})}
For every fixed strictly $2$-balanced graph $H$, there exists $c>0$
such that with high probability
\[
 \delta(G)\ge cn^{1-\frac{v_H-2}{e_H-1}}(\log n)^{\frac{1}{e_H-1}}.
\]
\end{theorem}

Bohman and Keevash conjectured that the resulting lower bound on the
number of steps is sharp up to a constant factor. This would determine
the order of the average degree of $G$, but still permit some vertices
to have substantially larger degrees. Their stronger conjecture
asserts that $\Delta(G)$ is of the same order as the lower bound in
Theorem~\ref{thm:min}. In the same paper, Bohman and Keevash obtained
upper bounds on $\alpha(G)$ when $H$ is a cycle, a complete graph of
order at least five or a strictly $2$-balanced graph satisfying an
additional extension condition. They suggested that their analysis of
independent sets might extend to every strictly $2$-balanced graph.

For $H=C_\ell$ with $\ell\ge4$, Picollelli~\cite{P} and Warnke~\cite{WC}
independently proved the maximum degree conjecture. As Picollelli observed
(see~\cite{WC}), a result of Alon, Krivelevich and Sudakov~\cite{AKS}
then gives a lower bound on $\alpha(G)$ matching the upper bound of
Bohman and Keevash. For $H=K_4$, Warnke~\cite{WK} proved the conjecture,
which also follows from an independent result of Wolfovitz~\cite{Wo}.

Our first main result confirms the maximum degree conjecture of
Bohman and Keevash \mbox{\cite[Conjecture~13.1]{BK}} in full generality.

\begin{theorem}\label{thm:max}
For every fixed strictly $2$-balanced graph $H$, there exists $C>0$
such that \mbox{with high probability}
\[
 \Delta(G)<Cn^{1-\frac{v_H-2}{e_H-1}}(\log n)^{\frac{1}{e_H-1}}.
\]
\end{theorem}

Combining our upper bound with Theorem~\ref{thm:min}, we see that,
with high probability, every vertex of $G$ has degree of the order
given in Theorem~\ref{thm:min}. Summing over all vertices determines
the number of edges in $G$ up to a constant factor.
This answers the question of
Erd\H{o}s, Suen and Winkler~\cite{ESW} on the typical size of $G$ for
every fixed strictly $2$-balanced graph $H$. It also confirms the
conjecture on the number of steps posed by Bohman and Keevash~\cite{BK}
and later discussed by Bennett and Bohman~\cite{BB} and Bennett and
Priestley~\cite{BP}.

Since every $H$-free graph is $K_r$-free for $r=\max\{4,v_H\}$,
Theorem~\ref{thm:max} and the degree-sequence bound of Davies et~al.~\cite{DDMNS}
give the lower bound in our second main result. We prove a matching
upper bound, extending the result of Bohman and Keevash to every
fixed strictly $2$-balanced graph~$H$.

\begin{theorem}\label{thm:ind}
For every fixed strictly $2$-balanced graph $H$, with high probability
\[
 \alpha(G)=\Theta_H\left(n^{\frac{v_H-2}{e_H-1}}
                 (\log n)^{\frac{e_H-2}{e_H-1}}\right).
\]
\end{theorem}

The rest of the paper is organised as follows. In Section~\ref{sec:prelim}
we introduce the notation and recall the estimates of Bohman and Keevash
for open pairs and closing probabilities. In Section~\ref{sec:count}
we prove the counting and probability estimates needed to control
overlaps among copies of $H$. Sections~\ref{sec:proof}~and~\ref{sec:ind}
are devoted to the proofs of Theorems~\ref{thm:max} and~\ref{thm:ind},
respectively. In Section~\ref{sec:ramsey} we use Theorem~\ref{thm:ind} and its proof to
obtain improved lower bounds for ordinary and bipartite Ramsey numbers
involving \mbox{complete bipartite graphs}.

\section{Preliminaries}\label{sec:prelim}
\subsection{Graph and process notation}\label{sec:notation}

All graphs considered in this paper are simple.
For a graph $J$, write $V_J$ and $E_J$ for its vertex and edge sets and
$N_J(u)$ for the neighbourhood of $u$. Write $J-u$ and $J+e$ for the
graphs obtained by deleting $u$ and adding $e$, respectively.
Graph intersections include all common vertices.

Fix a strictly $2$-balanced graph $H$ and let $\aut(H)$ be the number
of its automorphisms. For an injection $\psi$, write
$\psi(uv)=\{\psi(u),\psi(v)\}$ and $\psi(S)=\{\psi(e):e\in S\}$
for a set $S$ of pairs. For nonnegative integers $a,j$, let
$(a)_j=a(a-1)\cdots(a-j+1)$, with $(a)_0=1$.
For $b\in\mathbb R$, put $b_+=\max\{b,0\}$.

Let $G(i)$ be the graph after $i$ steps of the $H$-free process, with
edge set $E(i)$ and set of open pairs $O(i)$. A missing pair outside
$O(i)$ is \emph{closed}. Let $Q(i)$ be the number of ordered open pairs,
i.e.,~$Q(i)=2|O(i)|$.
If the process stops before step $i$, set $G(i)=G$ and $O(i)=\varnothing$.
Write $e_{i+1}$ for the next edge, $(\FF_i)$ for the natural filtration
and $\ind_D$ for the indicator of an event $D$.

Let $B$ be a graph on $[n]$, identified with its edge set. For distinct
pairs $e,z$, a \emph{witness} for $(e,z)$ in $B$ is an injection $\psi\colon V_H\to[n]$
with $e,z\in\psi(E_H)$ and $\psi(E_H)\setminus\{e,z\}\subseteq B$.
Let $N_B(e,z)$ be the number of such injections. For distinct $e,z\in O(i)$,
we say that $e$ \emph{closes} $z$ if adding $e$ makes $z$ closed,
which is equivalent to $N_{G(i)}(e,z)>0$.

For $uv\in O(i)$, let $C_{uv}(i)$ consist of both orientations of each
open pair closed by $uv$. By symmetry, $|C_{uv}(i)|/2$ choices of the
next edge close $uv$. Hence
\[
 \Pr(e_{i+1}=uv\mid\FF_i)=\frac2{Q(i)},\qquad
 \Pr(uv\text{ closes at step }i+1\mid\FF_i)=\frac{|C_{uv}(i)|}{Q(i)}.
\]

\subsection{Parameters and basic inequalities}\label{sec:parameters}

We follow Bohman and Keevash~\cite{BK} in our notation
for $p$, $\mu$, $s$, $\tm$, $m$, $Q(i)$, $q(t)$ and $c(t)$,
taking the integer part in the definition of $m$. Table~\ref{tab:params}
lists the parameters and estimates used below. We choose $\mu>0$ as in
Section~\ref{sec:early}, then $c_0\ge1$ sufficiently large as specified
at the end of Section~\ref{sec:proof}. The constants implicit in
$O_H(\cdot)$ depend only on $H$ and are independent of $c_0$.

\begin{table}[htb]
\centering
\caption{Parameters and estimates used in the proof}\label{tab:params}
\begingroup
\small
\setlength{\tabcolsep}{4pt}
\setlength{\extrarowheight}{0.25pt}
\renewcommand{\arraystretch}{1.0}
\begin{tabular}{@{}>{\raggedright\arraybackslash}p{.092\linewidth}
  >{\raggedright\arraybackslash}p{.333\linewidth}
  >{\raggedright\arraybackslash}p{\dimexpr.575\linewidth-4\tabcolsep\relax}@{}}
\toprule
\textbf{Symbol}&\textbf{Expression}&\textbf{Remark}\\
\midrule
$\sigma$ & $1/[16(e_H-1)]$ &
 $\zeta<\sigma<1/e_H$.\\[2pt]
$\zeta$ & $\sigma/(16e_H)$ &
 $2\zeta=\sigma/(8e_H)$ and
 $\lceil10\log n\rceil n^\zeta=o(p^{-1})$.\\[2pt]
$p$ & $n^{-(v_H-2)/(e_H-1)}$ &
 $n^{v_H-2}p^{e_H-1}=1$ and $2pt_{\max}\le1$.\\[2pt]
$\widetilde p$ & $pn^{2\zeta}$ &
 $n^{-1}<p<\widetilde p<1$ and $\widetilde p\,n^{4\sigma}\le n^{-11\sigma}$.\\[2pt]
$p_*$ & $pn^{\sigma/e_H}$ &
 $\widetilde p<p_*<1$ and $\widetilde p/p_*=n^{-7\sigma/(8e_H)}\le n^{-\sigma/(2e_H)}$.\\
\midrule
$s$ & $pn^2$ & $s>n$.\\[2pt]
$t_{\max}$ & $\mu(\log n)^{1/(e_H-1)}$ &
 $t_{\max}\to\infty$, $t_{\max}^{e_H-1}=\mu^{e_H-1}\log n$ and $4t_{\max}\le n^\zeta$.\\[2pt]
$m$ & $\lfloor st_{\max}\rfloor$ &
 $m\sim st_{\max}$, $2m/n^2\le2pt_{\max}$ and $4mn^{\zeta-2}\le\widetilde p$.\\[2pt]
$k$ & $\lceil c_0np(\log n)^{1/(e_H-1)}\rceil$ &
 $k-1<c_0np\,t_{\max}/\mu\le k$.
 \par $k\to\infty$, $np=o(k)$ and $k/n=o(\widetilde p)$.\\[2pt]
$c_L$ & $8e_H/\sigma$ &
 $6e_H/\sigma<c_L$.\\
\midrule
$t(i)$ & $i/s$ &
 $t(i+1)-t(i)=1/s$ and $t(m)\le t_{\max}$.\\[5pt]
$q(t),\,q_i$ &
 $\exp\!\left(-\dfrac{2e_H(2t)^{e_H-1}}{\aut(H)}\right),\enspace q_i=q(t(i))$ &
 $q_0=1$. For sufficiently small $\mu$ and $0\le i\le m$,
 $1\le q_i^{-1}\le q(t_{\max})^{-1}\le n^\zeta$.\\[6pt]
$c(t)$ & $\dfrac{4e_H(e_H-1)}{\aut(H)}(2t)^{e_H-2}q(t)$ &
 $c(t)=-q'(t)$ and
 $c(t)/q(t)=O_H(t_{\max}^{e_H-2})$ on $[0,t_{\max}]$.\\[6pt]
$Q(i)$ & $2|O(i)|$ &
 On $\Om_i$, $Q(i)\sim n^2q_i$ and
 $2/Q(i)\le4n^{\zeta-2}$ by \eqref{eq:open}.
 \par On $\Om_m$, $\sum_{i<m}2/Q(i)\le\widetilde p$.\\[5pt]
$\rho_i$ & $q_{i+1}/q_i$ &
 $\tfrac12\le\rho_i\le1$ and
 $\prod_{i=0}^{j-1}\rho_i=q_j$ for $0\le j\le m$.
 For $0\le\ell=O_H(\log n)$, $\rho_i^\ell=1-o(1/\log n)$ by \eqref{eq:rho}.\\[5pt]
$u_i$ & $\dfrac{m-i+e_H}{8n^2q_i}$ &
 $u_0\sim pt_{\max}/8$, $u_m\le\widetilde p^{\,2}$ and
 $u_i/u_{i+1}\le1+1/e_H$.
 \par $u_{i+1}\le pt_{\max}/q_i\le\widetilde p$ and
 $Q(i)u_{i+1}=O(m)$ on $\mathcal E_i$.\\
\bottomrule
\end{tabular}

\par\smallskip
\begin{minipage}{\linewidth}
\raggedright\small
\textit{Note.}
The estimates hold for all sufficiently large $n$ with $H,\mu,c_0$ fixed.
Unless otherwise stated, $0\le i<m$. The events $\Om_i$ are defined in
Section~\ref{sec:early}.
\end{minipage}
\endgroup
\end{table}

By~\cite[Lemma~3.1(ii)]{BK}, $\delta(H)\ge2$, and hence $e_H\ge v_H$ and
$n^{-1}<p<1$.
For $H'\subsetneq H$ with $v_{H'}\ge3$, strict $2$-balance
implies that the exponent of $n$ in $n^{v_H-v_{H'}}p^{e_H-e_{H'}}$ is
$2-v_{H'}+{(v_H-2)(e_{H'}-1)/(e_H-1)<0}$.
Like the exponents in $p$ and $(np)^{-1}$, it is a negative integer
multiple of $1/(e_H-1)$. By Table~\ref{tab:params}, we have the following
result, which will be used in subsequent estimates.
\begin{equation}\label{eq:strict}
 \max\bigl\{p,(np)^{-1}, n^{v_H-v_{H'}}p^{e_H-e_{H'}}\bigr\}\le n^{-16\sigma}.
\end{equation}
If $H'\cong K_2$ or $H'=H$, then $n^{v_H-v_{H'}}p^{e_H-e_{H'}}=1$.
Fix $x\in V_H$ and put $d=|N_H(x)|\ge2$. As $H-x$ has no isolated
vertices, $e_H-d\ge1$. By Table~\ref{tab:params},
\begin{equation}\label{eq:w}
 k^dn^{v_H-d-1}(p\tm)^{e_H-d}
 =k\left(\frac{k}{np}\right)^{d-1}\tm^{e_H-d}
 \ge c_0^{d-1}\mu^{e_H-d}\,k\log n .
\end{equation}

\subsection{Estimates for open pairs and their closure}\label{sec:early}

Let $V$ and $W_{\rm BK}$ denote $V$ and $W$ in~\cite{BK}.
By Table~\ref{tab:params}, we may choose $0<\epsilon<\zeta$ sufficiently
small and then $\mu>0$, both depending only on $H$, so that for $0\le t\le\tm$,
${e(t):=\exp\bigl(W_{\rm BK}(t^{e_H-1}+t)\bigr)-1\le n^\epsilon}$ and ${q(t)^{-V}\le n^\epsilon}$.

\begin{lemma}\label{lem:early}
With high probability, the process reaches step $m$ and the following
estimates hold uniformly for all $0\le i<m$ and all distinct
$e,e'\in O(i)$.
\begin{gather}
 Q(i)=(1+O(n^{-\sigma}))n^2q_i,\qquad
 \frac{|C_e(i)|}{Q(i)}=1-\rho_i+O(n^{-\sigma}/s),\label{eq:open}\\
 \frac{|C_e(i)\cap C_{e'}(i)|}{Q(i)}=O(n^{\zeta-\sigma}/s).
 \label{eq:intersection}
\end{gather}
\end{lemma}
\begin{proof}
We use the results of Bohman and Keevash~\cite{BK} and retain their
numbering. Let $s_e=n^{1/(2e_H)-\epsilon}$. By the choice of $\epsilon$
and $\mu$,
$\frac{e(t)+q(t)^{-1}}{s_e} =O(n^{-1/(2e_H)+2\epsilon})=o(n^{-2\sigma})$.

Take $A=\varnothing$, $\Gamma=K_2$ and let $J$ be the edgeless graph
on $V_\Gamma$. Since $K_2$ is $H$-free and $n,n^2p>1$, $Q(i)$ is
trackable. Applying Lemma~7.3 in the proof of Theorem~1.4 gives
$\Pr(\mathcal G_m\cap\mathcal H_m)=1-o(1)$. On this event Lemmas~6.1
and~8.4 apply to all relevant pairs through step~$m$. Since $e_H\ge3$, no pair closes when $i=0$.
Using $1/2\le\theta(t)<1$ and applying Theorem~1.4 and Corollary~6.2,
we obtain, for $t=t(i)$,
\[
 Q(i)/n^2=q_i(1+O(n^{-2\sigma})),\qquad
 p|C_e(i)|=c(t)(1+O(n^{-2\sigma}))+O(1/s_e).
\]

Combining the Taylor expansion
$\log\rho_i=-c(t)/(sq_i)+O_H(n^{o(1)}/s^2)$ with the relation
${1/(s_eq_i)=o(n^{-2\sigma})}$ and the parameter values in Table~\ref{tab:params}, we obtain
\[
 s\frac{|C_e(i)|}{Q(i)}
 =\frac{p|C_e(i)|}{Q(i)/n^2}
 =\frac{c(t)}{q_i}+O(n^{-\sigma})
 =s(1-\rho_i)+O(n^{-\sigma}).
\]
Finally, by Lemma~8.4, $|C_e(i)\cap C_{e'}(i)|\le p^{-1}n^{-1/e_H}$.
Dividing by $Q(i)$ and using the above estimate for $Q(i)$ together
with Table~\ref{tab:params}, we obtain \eqref{eq:intersection}.
\end{proof}

Fix the implied constants in \eqref{eq:open} and \eqref{eq:intersection}.
Let $\Om_i$ be the event that the process reaches step $i$ and that,
for every $0\le j\le\min\{i,m-1\}$, we have $O(j)\ne\varnothing$ and
both estimates hold at step $j$. Thus $\Om_i\in\FF_i$,
$\Om_{i+1}\subseteq\Om_i$ for $i<m$ and $\Pr(\Om_m^c)=o(1)$.

Applying the mean value theorem to $\log q$ and using Table~\ref{tab:params},
we obtain
\begin{equation}\label{eq:rho}
 0\le1-\rho_i=O_H(\tm^{e_H-2}/s),\qquad
 0\le1-\rho_i^\ell\le\ell(1-\rho_i)=o(1/\log n),
\end{equation}
for every integer $0\le\ell=O_H(\log n)$.

We next verify the estimates for $u_i$. Its definition gives
$u_0\sim p\tm/8$. By \eqref{eq:rho}, $\rho_i\ge1/2$, so
\[
 \frac{u_i}{u_{i+1}}=\rho_i\left(1+\frac1{m-i-1+e_H}\right)
 \le1+\frac1{e_H},\qquad
 u_{i+1}\le\frac{m+e_H}{4n^2q_i}
 \le\frac{p\tm}{q_i}\le\pt .
\]
On $\Om_i$, \eqref{eq:open} now gives $Q(i)u_{i+1}=O(m)$. Finally,
by \eqref{eq:strict}, $u_m/\pt^{\,2}\le e_H n^{-3\zeta}/(8(np)^2)=o(1)$.

\begin{lemma}\label{lem:close}
Let $S\subseteq O(i)$ be an $\FF_i$-measurable set with
$|S|=O_H(\log n)$. On $\Om_i$, the following estimate holds
uniformly in $i<m$ and $S$.
\[
 \Pr(\text{no pair in }S\text{ closes at step }i+1\mid\FF_i)
 =\rho_i^{|S|}+o(1/m).
\]
\end{lemma}
\begin{proof}
By symmetry, $\bigcup_{e\in S}C_e(i)$ consists of both orientations of
each open pair whose addition closes at least one pair in $S$. Hence,
by \eqref{eq:open}, \eqref{eq:intersection} and the Bonferroni inequalities,
\[
 \Pr(\text{no pair in }S\text{ closes at step }i+1\mid\FF_i)
 =1-\frac{\bigl|\bigcup_{e\in S}C_e(i)\bigr|}{Q(i)}
 =1-|S|(1-\rho_i)+O_H\left(\frac{|S|^2n^{\zeta-\sigma}}s\right).
\]
Since $0\le\rho_i\le1$, Taylor's theorem gives
$\rho_i^{|S|}=1-|S|(1-\rho_i)+O\bigl(|S|^2(1-\rho_i)^2\bigr)$.
By \eqref{eq:rho}, Table~\ref{tab:params} and $|S|=O_H(\log n)$,
\[
 m|S|^2\left(\frac{n^{\zeta-\sigma}}s+(1-\rho_i)^2\right)
 =O_H\left((\log n)^2\tm
   \left(n^{\zeta-\sigma}+\frac{\tm^{2e_H-4}}s\right)\right)=o(1).
\]
Thus the required probability is $\rho_i^{|S|}+o(1/m)$, uniformly in $i$ and $S$.
\end{proof}

For $e\in E(i+1)$, let $D_e(i)$ denote the number of pairs $z$ that close
at step $i+1$ and satisfy $N_{G(i+1)}(e,z)>0$. Set $D_e(i)=0$ if
$e\notin E(i+1)$ or the process terminates before step $i+1$.

\begin{lemma}\label{lem:De}
There exists a constant $c_H>0$ depending only on $H$ such that, with high
probability, the following inequality holds for every pair $e$.
\begin{equation}\label{eq:De}
 \sum_{i<m}\frac{D_e(i)}{q_i}\le c_H p^{-1}\tm^{e_H-2}.
\end{equation}
\end{lemma}
\begin{proof}
Fix a pair $e$ and let $r=\lceil10\log n\rceil$. Put
\[
 T:=\sum_{i<m}\frac{D_e(i)}{q_i}
 \qquad\text{and}\qquad
 T^{(r)}:=
 \sum_{\substack{(i_1,z_1),\ldots,(i_r,z_r)\\z_u\ne z_v\,(u<v)}}
 \;\prod_{j=1}^r\frac{1}{q_{i_j}},
\]
where the second sum runs over ordered $r$-tuples with $0\le i_j<m$
and $z_j$ counted by $D_e(i_j)$ for each~$j$.
Since each pair closes at most once and $q_i^{-1}\le n^\zeta$ by
Table~\ref{tab:params}, after $h<r$ distinct pairs have been chosen,
the remaining weight is at least $(T-hn^\zeta)_+$. Hence
$T^{(r)}\ge\prod_{h=0}^{r-1}(T-hn^\zeta)_+\ge(T-rn^\zeta)_+^r$.

For each such tuple, choose witnesses $\psi_j$ for $(e,z_j)$ in $G(i_j+1)$,
$1\le j\le r$. Put
$A_j=\psi_j(E_H)\setminus\{z_j\}$ and $A=\bigcup_{j=1}^r A_j$.
Since $z_j$ is open just before it closes, the edge selected at this
step must be the last edge of $A_j$. Moreover, closed pairs are never
selected, so $z_j\notin A$ for all $j$.

\setlength{\abovedisplayskip}{5pt plus 2pt minus 2pt}
\setlength{\belowdisplayskip}{5pt plus 2pt minus 2pt}
Fix the pairs and witnesses. Assign distinct indices $0\le i_a<m$ to
the edges $a\in A$ and put
$i_{z_j}=\max_{a\in A_j}i_a$.
Set $U=A\cup\{z_1,\ldots,z_r\}$. For $0\le i\le m$, let
\[
 \mathcal P_i=\Om_i
 \cap\bigcap_{a\in A:\,i_a<i}\{e_{i_a+1}=a\}
 \cap\bigcap_{u\in U}\{u\in O(\min\{i,i_u\})\}.
\]
Then $\mathcal P_i\in\FF_i$ and, since pairs never reopen,
$\mathcal P_{i+1}\subseteq\mathcal P_i$ for $i<m$. Write $\mathcal P=\mathcal P_m$.
On $\mathcal P_i$ we have $S_i:=\{u\in U:i_u>i\}\subseteq O(i)$.
If $i=i_a$ for some $a\in A$, then $\mathcal P_{i+1}$ requires $e_{i+1}=a$,
so \eqref{eq:open} gives
$\Pr(\mathcal P_{i+1}\mid\FF_i)\le 2/Q(i)=(1+O(n^{-\sigma}))\,2/(n^2q_i)$.
Otherwise, $\mathcal P_{i+1}$ requires every pair in $S_i$ to remain open.
In particular, none may close, so Lemma~\ref{lem:close} gives
$\Pr(\mathcal P_{i+1}\mid\FF_i)\le\rho_i^{|S_i|}+o(1/m)$.
Since $|S_i|\le re_H$, Table~\ref{tab:params} gives
$\rho_i^{|S_i|}=1-o(1/\log n)$. There are only $|A|=O_H(\log n)$
prescribed steps. Hence including the factors $\rho_i^{|S_i|}$ at these
steps changes the upper bound by a~factor~of~$1+o(1)$.~As
\[
 \prod_{i<m}\rho_i^{|S_i|}
 =\prod_{u\in A\cup\{z_1,\ldots,z_r\}}
 \prod_{i<i_u}\rho_i
 =\prod_{a\in A}q_{i_a}\prod_{j=1}^r q_{i_{z_j}},
\]
iterating $\Pr(\mathcal P_{i+1})=\E[\ind_{\mathcal P_i}\Pr(\mathcal P_{i+1}\mid\FF_i)]$ gives
\[
 \Pr(\mathcal P)
 \le(1+o(1))\prod_{a\in A}\frac{2}{n^2q_{i_a}}
 \prod_{i<m}\rho_i^{|S_i|}
 =(1+o(1))\left(\frac{2}{n^2}\right)^{|A|}
 \prod_{j=1}^r q_{i_{z_j}}.
\]

On $\mathcal P$, each $z_j$ is counted by $D_e(i_{z_j})$ and hence has
weight $q_{i_{z_j}}^{-1}$. Thus the product of their weights cancels the
last product.
There are at most $m^{|A|}$ choices for the indices.
Since each nonzero
term of $T^{(r)}$ on $\Om_m$ is counted at least once and
\mbox{$2m/n^2\le2p\tm$} \mbox{by Table~\ref{tab:params}, we obtain}
\[
 \E[\ind_{\Om_m}T^{(r)}]
 \le(1+o(1))
 \sum_{(z_1,\psi_1),\ldots,(z_r,\psi_r)}
 (2p\tm)^{|A|},
\]
where the sum is over distinct pairs $z_j\ne e$ and injections $\psi_j$
such that $e,z_j\in\psi_j(E_H)$ and \mbox{$z_j\notin A$ for every $j$}.
We now estimate the sum. Start with $e$ and add the copies $\psi_j(H)$
in order. Let $H'$ be the preimage of the intersection of $\psi_j(H)$
with the preceding union. Since the intersection contains $e$ but
not $z_j$, we have $e_{H'}\ge1$, $H'\subsetneq H$, and $A_j$ adds
exactly $e_H-e_{H'}-1$ new edges to $A$.

There are $O_H(1)$ choices for $H'$ and the preimages of $e$ and $z_j$.
The ends of $e$ are fixed up to order. Each of the other $v_{H'}-2$
common vertices has $O_H(r)$ possible images, while each remaining
vertex has at most $n$ choices. Since $2\tm\ge1$ for large $n$, the
contribution for each fixed $H'$ is \mbox{at most a constant times}
\[
 r^{v_{H'}-2}n^{v_H-v_{H'}}
 (2p\tm)^{e_H-e_{H'}-1}
 \le\frac{(2\tm)^{e_H-2}}p
 \left(r^{v_{H'}-2}n^{v_H-v_{H'}}
 p^{e_H-e_{H'}}\right).
\]
If $H'\cong K_2$, the expression in parentheses is $1$ by
Table~\ref{tab:params}. Otherwise $v_{H'}\ge3$, and by \eqref{eq:strict}
it is at most
$r^{v_{H'}-2}n^{-16\sigma}=o(1)$.
Thus each successive sum is $O_H(p^{-1}\tm^{e_H-2})$. Since the initial
edge $e$ has weight $2p\tm\le1$, summing over the $r$ copies gives
$\E[\ind_{\Om_m}T^{(r)}]
 \le(C_Hp^{-1}\tm^{e_H-2})^r$
for some constant $C_H>0$ depending only on $H$.
By Table~\ref{tab:params}, $rn^\zeta=o(p^{-1})$. Hence, for sufficiently
large $n$, if $T>3C_Hp^{-1}\tm^{e_H-2}$, then
\[
 T^{(r)}\ge(T-rn^\zeta)_+^r \ge\left(2C_Hp^{-1}\tm^{e_H-2}\right)^r.
\]
Markov's inequality and a union bound over all pairs $e$ now give a
failure probability of at most
$\Pr(\Om_m^c)+\binom n2\,2^{-r}=o(1)$.
This proves \eqref{eq:De} with $c_H=3C_H$.
\end{proof}

\section{A weighted count of overlapping copies}\label{sec:count}

For each $k$-set $W\subseteq[n]$ and $v_0\in[n]\setminus W$, consider
the injections $f\colon V_{H-x}\to[n]\setminus\{v_0\}$ with
$f(N_H(x))\subseteq W$. Choose in advance one representative for each
possible image $f(V_{H-x})$. Write $\Phi_W$ for this family, suppressing
$v_0$ in the notation, and put $E_f=f(E_{H-x})$.
Suppose $W\subseteq N_G(v_0)$. If $E_f\subseteq E(m)$ for some $f\in\Phi_W$,
mapping $x$ to $v_0$ would give a copy of $H$ in $G$.
Thus $E_f\not\subseteq E(m)$ for every $f\in\Phi_W$.

Before choosing representatives, we have $(k)_d(n-d-1)_{v_H-d-1}$
injections, at most $(v_H-1)!$ per vertex image. For a fixed pair $z$,
there are $O_H(1)$ choices for the preimages of its ends. Prescribing
each image reduces the count by a factor of order $k$ or $n$. Hence
\begin{equation}\label{eq:family}
 |\Phi_W|=\Theta_H(k^dn^{v_H-d-1}),\qquad
 |\{f\in\Phi_W:z\in E_f\}|=O_H(|\Phi_W|/k^2)
 \quad\text{for every pair }z .
\end{equation}
Since a witness for a closed pair may contain $v_0$, we introduce a new
vertex $x_*\notin[n]$. For $f\in\Phi_W$, let $H_f$ be the copy of $H$
obtained by extending $f$ to map $x$ to $x_*$. We consider these copies
and all copies of $H$ in $[n]$.

For $B,S\subseteq\binom{[n]}2$, put $\omega_B(S)=\pt^{\,|S\setminus B|}$.
For a graph $J$ on a subset of $[n]\cup\{x_*\}$, we count only edges
within $[n]$, so $\omega_B(J)=\omega_B(E_J\cap\binom{[n]}2)$. In particular,
$\omega_B(H_f)=\omega_B(E_f)$. Since $0<\pt<1$, for any two sets of pairs $S,T$ in $[n]$ we have
\begin{equation}\label{eq:omega}
 \omega_B(S)\omega_B(T)\le\omega_B(S\cup T).
\end{equation}

Let $\mathbf J=(J_1,\ldots,J_\ell)$ be an ordered tuple of the copies
described above, with $2\le\ell\le4$ and repetitions allowed.
Write $\Gamma_j=J_1\cup\cdots\cup J_j$ for $1\le j\le\ell$
and $I_j=J_j\cap\Gamma_{j-1}$ for $2\le j\le\ell$. The family
$\mathcal J$ consists of the tuples satisfying the following conditions.
\begin{enumerate}[label=\textup{(\roman*)},leftmargin=2.5em,topsep=3pt,itemsep=1pt,parsep=0pt]
 \item $J_1=H_f$ for some $f\in\Phi_W$.
 \item $e_{I_j}\ge1$ for every $2\le j\le\ell$.
 \item There exists some $j$ with $2\le j\le\ell$ such that $v_{I_j}\ge3$ and $I_j\subsetneq J_j$.
\end{enumerate}
We give each tuple in $\mathcal J$ the weight of its union and put
\begin{equation}\label{eq:R}
 R(B)=\pt\sum_{f\in\Phi_W}\omega_B(E_f)
       +\sum_{\mathbf J\in\mathcal J}\omega_B(\Gamma_\ell).
\end{equation}

\begin{lemma}\label{lem:delete}
With high probability, for every $k$-set $W\subseteq[n]$ and every
$v_0\in[n]\setminus W$, there is a set $L\subseteq E(m)$ such that
\begin{equation}\label{eq:delete}
 |L|\le c_L k,\qquad R(E(m)\setminus L)\le k .
\end{equation}
\end{lemma}
\begin{proof}
Fix $v_0$ and $W$. For a fixed set $S$ of pairs, assign its members to
distinct steps among the first $m$ steps. By Table~\ref{tab:params}, on
$\Om_i$ the conditional probability of selecting a given pair at step
$i+1$ is at most $4n^{\zeta-2}$. Since $\Om_{i+1}\subseteq\Om_i$,
we condition successively at the prescribed steps, starting with the last
one. Thus the probability that $\Om_m$ holds and all the prescribed
choices are made is at most $(4n^{\zeta-2})^{|S|}$. Summing over
at most $m^{|S|}$ assignments and using Table~\ref{tab:params}, we obtain
\begin{equation}\label{eq:fixed}
 \Pr(\Om_m\cap\{S\subseteq E(m)\})
 \le (4mn^{\zeta-2})^{|S|}\le\pt^{\,|S|}.
\end{equation}

For a set $D$ of pairs, let $\mathcal B_D$ be the event that $\Om_m$
holds, $D\subseteq E(m)$ and no set $L\subseteq E(m)$ satisfies
\eqref{eq:delete}.
If we can show that $\Pr(\mathcal B_\varnothing)\le n^{-3k}$ for every
choice of $v_0$ and $W$, then, since there are at most $n^{k+1}$ such
choices, a union bound gives a failure probability of at most
\[
 \Pr(\Om_m^c)+n^{k+1}n^{-3k}=o(1).
\]
It therefore remains to prove that
\[
 \Pr(\mathcal B_\varnothing)\le n^{-3k}.
\]

Suppose otherwise. With $p_*$ as in Table~\ref{tab:params}, choose a
fixed set $L$ maximizing $\Pr(\mathcal B_D)/p_*^{|D|}$ over all
$D\subseteq\binom{[n]}2$. Comparing $L$ with $\varnothing$
and using \eqref{eq:fixed} and Table~\ref{tab:params}, we obtain
\[
 n^{-3k}<\Pr(\mathcal B_\varnothing)
 \le\frac{\Pr(\mathcal B_L)}{p_*^{|L|}}
 \le\left(\frac{\pt}{p_*}\right)^{|L|}
 \le n^{-\sigma|L|/(2e_H)}.
\]
Thus $|L|<6e_Hk/\sigma<c_Lk$.
Put $B=E(m)\setminus L$. Since
$L\subseteq E(m)$ on $\mathcal B_L$, the definition of $\mathcal B_L$
gives $R(B)>k$. Hence
\begin{equation}\label{eq:bad-mean}
 \E[R(B)\mid\mathcal B_L]>k.
\end{equation}
For any set $T$ of pairs disjoint from $L$, comparing $L$ with
$L\cup T$ gives
${\Pr(T\subseteq B\mid\mathcal B_L) =\frac{\Pr(\mathcal B_{L\cup T})}{\Pr(\mathcal B_L)} \le p_*^{|T|}}$.
If $T\cap L\ne\varnothing$, the probability is zero. Thus, for every
set $T$ of pairs,
\begin{equation}\label{eq:conditional-pairs}
 \Pr(T\subseteq B\mid\mathcal B_L)\le p_*^{|T|}.
\end{equation}

We now estimate the conditional expectation in \eqref{eq:bad-mean}.
Since $S\cap B=T$ implies $T\subseteq B$, by \eqref{eq:conditional-pairs}
we have
\[
 \begin{aligned}
 \E[\omega_B(S)\mid\mathcal B_L]
 &=\sum_{T\subseteq S}\pt^{\,|S|-|T|}
    \Pr(S\cap B=T\mid\mathcal B_L)\\
 &\le\sum_{T\subseteq S}\pt^{\,|S|-|T|}p_*^{|T|}
  =(\pt+p_*)^{|S|}\le(2p_*)^{|S|}.
 \end{aligned}
\]

Consider a single copy $H_f$ or a tuple in $\mathcal J$. Fix one of
the $O_H(1)$ ways of identifying vertices and let $\Gamma$ be the union
of the copies. Put $d_*=|N_\Gamma(x_*)|$. Since all neighbours of $x_*$
lie in $W$, there are at most $k^{d_*}n^{v_\Gamma-1-d_*}$ choices for
the vertex images. Only the $e_\Gamma-d_*$ edges within $[n]$ enter
the weight. Since $k/n\le p_*$ by Table~\ref{tab:params} and
$e_\Gamma\le4e_H$, summing the conditional expectations over all
choices of the vertex images gives an upper bound of
\[
 k^{d_*}n^{v_\Gamma-1-d_*}(2p_*)^{e_\Gamma-d_*}
 \le n^{v_\Gamma-1}(2p_*)^{e_\Gamma}
 \le 2^{4e_H}n^{4\sigma}n^{v_\Gamma-1}p^{e_\Gamma}.
\]

For a single copy, $n^{v_H-1}p^{e_H}=np$ by Table~\ref{tab:params}.
For a tuple in $\mathcal J$, the $j$th copy adds $v_H-v_{I_j}$ vertices
and $e_H-e_{I_j}$ edges for $j\ge2$. Hence
$n^{v_\Gamma-1}p^{e_\Gamma} =np\prod_{j=2}^{\ell}n^{v_H-v_{I_j}}p^{e_H-e_{I_j}}$.
By (ii), each $I_j$ contains an edge. If $I_j\cong K_2$ or $I_j=J_j$,
the corresponding factor is $1$. Otherwise, by \eqref{eq:strict}, it is
at most $n^{-16\sigma}$. By (iii), at least one factor is at most
$n^{-16\sigma}$, so $n^{v_\Gamma-1}p^{e_\Gamma}\le np\,n^{-16\sigma}$.

Combining the two sums in \eqref{eq:R} and keeping the factor $\pt$
in the first sum, we obtain
\[
 \E[R(B)\mid\mathcal B_L]
 =O_H\left(np\,n^{4\sigma}(\pt+n^{-16\sigma})\right)
 =O_H\left(np\,n^{-11\sigma}\right)=o(k)
\]
by Table~\ref{tab:params}. This contradicts \eqref{eq:bad-mean} and completes the proof.
\end{proof}

\section{Proof of Theorem~\ref{thm:max}}\label{sec:proof}

To establish Theorem~\ref{thm:max}, it suffices to prove $\Pr(\Delta(G)\ge k)=o(1)$ for large $n$.
Let $\HH$ be the intersection of $\Om_m$ and the events in
Lemmas~\ref{lem:De} and~\ref{lem:delete}. By these lemmas and
Lemma~\ref{lem:early}, we have $\Pr(\HH^c)=o(1)$.
For $v_0\in[n]$, a $k$-set $W\subseteq[n]\setminus\{v_0\}$ and
$L\subseteq\binom{[n]}2$ with $|L|\le c_L k$, let $\mathcal A(v_0,W,L)$
be the event that $\HH$ holds, $E_f\not\subseteq E(m)$ for every
$f\in\Phi_W$ and $R(E(m)\setminus L)\le k$.

Suppose that $\HH$ holds and $\Delta(G)\ge k$.
Choose $v_0$ as a vertex with maximum degree and a $k$-set $W\subseteq N_G(v_0)$.
By Lemma~\ref{lem:delete}, there exists a subset $L\subseteq E(m)$ satisfying \eqref{eq:delete}. Hence
\[
 \{\Delta(G)\ge k\}\subseteq \HH^c\cup\bigcup_{v_0,W,L}\mathcal A(v_0,W,L).
\]
Since the triple may depend on the process, we take a union bound to obtain
\[
 \Pr(\Delta(G)\ge k)
 \le\Pr(\HH^c)+\Pr\Bigl(\bigcup_{v_0,W,L}\mathcal A(v_0,W,L)\Bigr)
 \le\Pr(\HH^c)+\sum_{v_0,W,L}\Pr(\mathcal A(v_0,W,L)).
\]
One can verify directly that the number of triples is at most $n\binom{n-1}{k}\sum_{j=0}^{c_Lk}\binom{\binom n2}{j}
\le n^{(2c_L+3)k}$.

Fix a triple $(v_0,W,L)$ and write $\mathcal A=\mathcal A(v_0,W,L)$.
If we can construct a positive martingale $M_i=M_i(v_0,W,L)$ with $M_0=1$ such that
\[
 \mathcal A\subseteq\{M_m\ge n^{(2c_L+5)k}\},
\]
then, since $\E M_m=1$, Markov's inequality gives
$\Pr(\mathcal A)\le\Pr(M_m\ge n^{(2c_L+5)k})\le n^{-(2c_L+5)k}$.
Summing over all triples, we obtain
\[
 \Pr(\Delta(G)\ge k)
 \le\Pr(\HH^c)+n^{(2c_L+3)k}\cdot n^{-(2c_L+5)k}
 =\Pr(\HH^c)+n^{-2k}=o(1).
\]

It therefore remains to construct a positive martingale $(M_i)_{i=0}^m$
with $M_0=1$ and prove that, on~$\mathcal A$,
\[
 \log M_m\ge (2c_L+5)k\log n.
\]

\subsection{Construction of the martingale and a lower bound for \texorpdfstring{$\log M_m$}{log M\_m}}\label{sec:martingale}

For $0\le i\le m$, let
$\Phi_i=\{f\in\Phi_W:E_f\cap L=\varnothing,\ E_f\subseteq E(i)\cup O(i)\}$.
We say that $f$ is \emph{active} at time $i$ if $f\in\Phi_i$.
Since closed pairs never
reopen, $\Phi_{i+1}\subseteq\Phi_i$.
For $f\in\Phi_0$, put $a_i(f)=|E_f\setminus E(i)|$. If $f\in\Phi_i$,
then $a_i(f)=|E_f\cap O(i)|$. Give selected edges weight $1$, open
pairs weight $u_i$ and closed pairs weight $0$. For each
$f\in\Phi_0$, define its weight as the product of the weights of the
pairs in $E_f$. Let $X_i$ denote the total weight of all $f\in\Phi_0$.
Since every $f\in\Phi_0\setminus\Phi_i$ has weight zero, we have
$X_i=\sum_{f\in\Phi_i}u_i^{a_i(f)}$.

By \eqref{eq:family} and $|L|\le c_Lk$, we obtain
\[
 |\Phi_W\setminus\Phi_0|
 \le\sum_{z\in L}|\{f\in\Phi_W:z\in E_f\}|
 =O_H\left(\frac{|L|}{k^2}|\Phi_W|\right)=o(|\Phi_W|).
\]
Thus $|\Phi_0|\sim|\Phi_W|$. Since all pairs are initially open,
\eqref{eq:family}, Table~\ref{tab:params} and \eqref{eq:w} give
\begin{equation}\label{eq:initial}
 X_0=|\Phi_0|u_0^{e_H-d}
 \ge c_1k^dn^{v_H-d-1}(p\tm)^{e_H-d}
 \ge c_1c_0^{d-1}\mu^{e_H-d}k\log n
\end{equation}
for some $c_1=c_1(H)>0$ independent of $c_0$.

Fix $i<m$ with $O(i)\ne\varnothing$ and write $u=u_{i+1}$.
For $e\in O(i)\setminus L$, let
\[
 C_i^L(e)=\{z\in O(i)\setminus\{e\}:N_{E(i)\setminus L}(e,z)>0\}.
\]
For $e\in O(i)\cap L$, put $C_i^L(e)=\varnothing$.
Keeping $E(i)$ and $O(i)$ fixed, replace $u_i$ by $u$ and put
\[
 X_i^+=\sum_{f\in\Phi_i}u^{a_i(f)},\qquad
 g_i(e)=\sum_{f\in\Phi_i:\,e\in E_f}u^{a_i(f)-1},\qquad
 y_i(e)=\sum_{f\in\Phi_i:\,E_f\cap C_i^L(e)\ne\varnothing}u^{a_i(f)}.
\]
Before taking closures into account, selecting $e$ increases the weight
of each $f\in\Phi_i$ with $e\in E_f$ by
$u^{a_i(f)-1}-u^{a_i(f)}=(1-u)u^{a_i(f)-1}$.
Thus the total increase is $(1-u)g_i(e)$. Each $f$ counted by $y_i(e)$
becomes inactive and is counted only once, at its weight before this increase.

We use a bar to denote the uniform average over $e\in O(i)$. We first show that,
on $\Om_i$,
\begin{equation}\label{eq:drift}
 X_i-X_i^++\overline{y_i}\le\tfrac13\overline{g_i}.
\end{equation}
Fix $f\in\Phi_i$ and put $a=a_i(f)$. If $a=0$, the contributions of $f$
to the two sides of \eqref{eq:drift} are both $0$, so the inequality holds
in this case.
Suppose that $a\ge1$. Since each of the $a$ open pairs in $E_f$ is
selected with probability $2/Q(i)$, the contribution of $f$ to
$\overline{g_i}$ is
$\frac{2a}{Q(i)}u^{a-1}$.
By Lemma~\ref{lem:close},
\[
 \begin{aligned}
 &\Pr(E_f\cap C_i^L(e_{i+1})\ne\varnothing\mid\FF_i)\\
 &\qquad\le\Pr(\text{some open pair in }E_f\text{ closes at step }i+1\mid\FF_i) \le1-\rho_i^a+\varepsilon_n,
 \end{aligned}
\]
where $0\le\varepsilon_n=o(1/m)$ uniformly in $i$ and $f$. Hence the
contribution of $f$ to the left-hand side of \eqref{eq:drift} is at most
$u_i^a-u^a+(1-\rho_i^a+\varepsilon_n)u^a=u_i^a-(\rho_i u)^a+\varepsilon_n u^a$.
By Table~\ref{tab:params},
$u_i-\rho_i u=\frac1{8n^2q_i}$ and $\left(\frac{u_i}{u}\right)^{a-1} \le\left(1+\frac1{e_H}\right)^{e_H}<3$.
Since $u_i\ge\rho_i u$, we have
\[
 u_i^a-(\rho_i u)^a \le a(u_i-\rho_i u)u_i^{a-1} =\frac{au_i^{a-1}}{8n^2q_i}.
\]
Using $Q(i)\sim n^2q_i$ and $Q(i)u=O(m)$ from \mbox{Table~\ref{tab:params},
we obtain}
\[
 \frac{u_i^a-(\rho_i u)^a+\varepsilon_nu^a}
 {(2a/Q(i))u^{a-1}}
 \le\frac{Q(i)}{16n^2q_i}
 \left(\frac{u_i}{u}\right)^{a-1}
 +\frac{\varepsilon_nQ(i)u}{2a}
 \le\frac3{16}+o(1)<\frac13.
\]
Summing over $f\in\Phi_i$ proves \eqref{eq:drift}.

Let $M_0=1$ and put
$\widehat g_i(e)=\min\{g_i(e),1\}$. If $O(i)=\varnothing$, set
$M_{i+1}=M_i$. Otherwise, let
\begin{equation}\label{eq:martingale}
 M_{i+1}=M_i\,
 \frac{1+y_i(e_{i+1})-\widehat g_i(e_{i+1})/2}
      {1+\overline{y_i}-\overline{\widehat g_i}/2}.
\end{equation}
Since $y_i(e)\ge0$ and $\widehat g_i(e)\le1$, the numerator is at least
$1/2$. Given $\FF_i$, the next edge is uniform on $O(i)$, so the
denominator is the conditional expectation of the numerator. Thus, for
each fixed triple, $(M_i)$ is a positive martingale with $\E M_m=1$.

We next give a lower bound for $\log M_m$ on $\Om_m$.
Write $e=e_{i+1}$ and $u=u_{i+1}$.
By Table~\ref{tab:params}, $u\le\pt=o(1)$, so $1-u\ge\log2$ for large $n$.
Since $y_i(e)\ge0$ and $0\le\widehat g_i(e)\le1$, we have
\[
 \begin{aligned}
 \log\left(1+y_i(e)-\tfrac12\widehat g_i(e)\right)
 &\ge \log(1+y_i(e))+\log\left(1-\tfrac12\widehat g_i(e)\right)\\
 &\ge y_i(e)-\tfrac12y_i(e)^2-\widehat g_i(e)\log2\\
 &\ge y_i(e)-\tfrac12y_i(e)^2-(1-u)g_i(e),
 \end{aligned}
\]
where the second inequality follows from
$\log(1+y_i(e))\ge y_i(e)-y_i(e)^2/2$ and the concavity of the
logarithm on $[1/2,1]$.
For the denominator in \eqref{eq:martingale}, using \eqref{eq:drift} and
$g_i-\widehat g_i=(g_i-1)_+$, we obtain
\[
 \begin{aligned}
 \log(1+\overline{y_i}-\tfrac12\overline{\widehat g_i})
 &\le\overline{y_i}-\tfrac12\overline{\widehat g_i}\\
 &\le X_i^+-X_i+\tfrac13\overline{g_i}
                 -\tfrac12\overline{\widehat g_i} \le X_i^+-X_i+\tfrac13\overline{(g_i-1)_+}.
 \end{aligned}
\]
Combining these two bounds gives
\begin{equation}\label{eq:log}
 \log\frac{M_{i+1}}{M_i}
 \ge X_i-X_i^++y_i(e)-(1-u)g_i(e)
 -\tfrac12y_i(e)^2-\tfrac13\overline{(g_i-1)_+}.
\end{equation}

It remains to relate the first four terms on the right-hand side
of \eqref{eq:log} to $X_i-X_{i+1}$.
Let $\Phi_i^{(1)}$ consist of the injections $f\in\Phi_i$ with
$E_f\cap C_i^L(e)\ne\varnothing$, and put
$\Phi_i^{(2)}=(\Phi_i\setminus\Phi_{i+1})\setminus\Phi_i^{(1)}$.
Since
$a_{i+1}(f)=a_i(f)-\ind_{\{e\in E_f\}}$,
the total weight after selecting $e$ and before taking closures into
account is $X_i^++(1-u)g_i(e)$. Thus
\[
 X_i^++(1-u)g_i(e)-X_{i+1} =\sum_{f\in\Phi_i\setminus\Phi_{i+1}}u^{a_{i+1}(f)}.
\]

Each $f\in\Phi_i^{(1)}$ contributes $u^{a_i(f)}$ to $y_i(e)$.
If~$e\in E_f$, then
$u^{a_{i+1}(f)}-u^{a_i(f)}=(1-u)u^{a_{i+1}(f)}$.
If~$e\notin E_f$, then $u^{a_{i+1}(f)}-u^{a_i(f)}=0$.
No member of $\Phi_i^{(2)}$ contributes to $y_i(e)$. Hence
\begin{equation}\label{eq:two}
 \begin{aligned}
 Z_i
 &:=X_i^++(1-u)g_i(e)-X_{i+1}-y_i(e)\\
 &=(1-u)\sum_{f\in\Phi_i^{(1)}:\,e\in E_f}u^{a_{i+1}(f)}
   +\sum_{f\in\Phi_i^{(2)}}u^{a_{i+1}(f)}.
 \end{aligned}
\end{equation}

Taking \eqref{eq:two} together with \eqref{eq:log}, we obtain
\[
 \log\frac{M_{i+1}}{M_i}
 \ge X_i-X_{i+1}-Z_i-\tfrac12y_i(e)^2
 -\tfrac13\overline{(g_i-1)_+}.
\]
Since $M_0=1$, summing over $i<m$ gives
\begin{equation}\label{eq:lower}
 \log M_m\ge X_0-X_m-
 \sum_{i<m}\left(Z_i+\tfrac12y_i(e_{i+1})^2+
         \tfrac13\overline{(g_i-1)_+}\right).
\end{equation}

\subsection{Estimating the terms in the lower bound}\label{sec:errors}

On $\mathcal A$, put $B=E(m)\setminus L$. In view of \eqref{eq:initial}
and \eqref{eq:lower}, it suffices to show that
\begin{equation}\label{eq:errors}
 X_m+\sum_{i<m}\left(Z_i+y_i(e_{i+1})^2+\overline{(g_i-1)_+}\right)
 \le c_2\bigl(R(B)+|L|\log n\bigr)
\end{equation}
for some $c_2=c_2(H)>0$ independent of $c_0$.

Write $e=e_{i+1}$ and $u=u_{i+1}$ at step $i+1$. For $f\in\Phi_0$
and $S\subseteq E_f$, we have $S\cap L=\varnothing$. Since
$E(i)\subseteq E(i+1)\subseteq E(m)$, Table~\ref{tab:params} gives
\begin{equation}\label{eq:boundweight}
 u^{|S\setminus E(i)|}
 \le u^{|S\setminus E(i+1)|}
 \le\pt^{\,|S\setminus B|}
 =\omega_B(S).
\end{equation}

We shall also use the following observation. For each pair $z$ closed
by $e$, fix a witness for $(e,z)$ in $G(i)$ and denote its image by $J$.
If $z\in C_i^L(e)$, choose a witness in $E(i)\setminus L$. Since
$e\notin L$, we have $E_J\setminus\{z\}\subseteq B$.
If $z\notin C_i^L(e)$, then some $b\in E_J\setminus\{z\}$ belongs to $L$.
Otherwise, $e\notin L$ and $E_J\setminus\{e,z\}\subseteq E(i)\setminus L$,
contrary to the choice of $z$. Since $E_J\setminus\{z\}\subseteq E(i+1)$,
we have $N_{G(i+1)}(b,z)>0$. Thus~$D_b(i)$ counts~$z$.

\subsubsection{Estimation of \texorpdfstring{$X_m+\sum_{i<m}y_i(e_{i+1})^2$}{Xm+i<myi(ei+1)2}.}
\label{sec:errors-first}
On $\mathcal A$, every $f\in\Phi_m$ satisfies $E_f\not\subseteq E(m)$.
Thus $a_m(f)=|E_f\setminus B|\ge1$. By Table~\ref{tab:params},
${u_m^{a_m(f)} \le\pt^{\,2a_m(f)} \le\pt^{\,a_m(f)+1} =\pt\,\omega_B(E_f)}$.

Expand $y_i(e)^2$ over ordered pairs $(f,g)$ in $\Phi_i^{(1)}$.
For a diagonal term, $a_i(f)\ge1$, so \eqref{eq:boundweight} gives
$u^{2a_i(f)}\le\pt\,u^{a_i(f)}\le\pt\,\omega_B(E_f)$.
Since each injection becomes inactive at most once, it occurs in at
most one diagonal term. Moreover, such an injection does not contribute
to $X_m$. Hence
\[
 X_m+\sum_{i<m}\sum_{f\in\Phi_i^{(1)}}u_{i+1}^{2a_i(f)}
 \le\pt\sum_{f\in\Phi_W}\omega_B(E_f).
\]

Now let $f\ne g$. Choose
$z\in E_f\cap C_i^L(e)$ and $z'\in E_g\cap C_i^L(e)$,
and let $J,J'$ be the images of the corresponding witnesses.
By the choice of $z$ and $z'$ and the definition of a witness,
$H_f$ and $J$ share the~edge~$z$, $J$ and $J'$ share the~edge~$e$,
and $J'$ and $H_g$ share the~edge~$z'$.
Here~$z=z'$ and~$J=J'$~are~allowed.

If some edge of $H_g$ incident with $x_*$ does not belong to $H_f$,
then this edge does not belong to $J\cup J'$, since
$x_*\notin V_J\cup V_{J'}$. Thus
$H_g\cap(H_f\cup J\cup J')\subsetneq H_g$.
This intersection contains $x_*$ and both ends of $z'$. Hence
$(H_f,J,J',H_g)\in\mathcal J$.
Otherwise, all $d\ge2$ edges of $H_g$ incident with $x_*$ belong to $H_f$.
Since $f\ne g$, the choice of $\Phi_W$ gives $V_{H_f}\ne V_{H_g}$.
Thus $H_f\cap H_g$ is a proper subgraph of $H_g$ with at least three
vertices. Adding $J'$ along $z'$ and then $J$ along $e$, we obtain
$(H_f,H_g,J',J)\in\mathcal J$.
In either case, $E_J\setminus\{z\}$ and $E_{J'}\setminus\{z'\}$ are
contained in $B$. By \eqref{eq:boundweight} and \eqref{eq:omega},
\[
 u^{a_i(f)+a_i(g)}
 \le\omega_B(E_f)\omega_B(E_g)
 \le\omega_B(E_f\cup E_g)
 =\omega_B(H_f\cup J\cup J'\cup H_g).
\]
The first copy determines $f$, and the only other copy containing $x_*$
determines $g$. Since $f$ becomes inactive at a unique step, the tuple
also determines $i$. Hence
\[
 \sum_{i<m}\sum_{f,g\in\Phi_i^{(1)}:\,f\ne g}u_{i+1}^{a_i(f)+a_i(g)}
 \le\sum_{\mathbf J\in\mathcal J}\omega_B(\Gamma_\ell).
\]
Adding the two bounds and using \eqref{eq:R}, we obtain
$X_m+\sum_{i<m}y_i(e_{i+1})^2\le R(B)$.

\subsubsection{Estimation of \texorpdfstring{$\sum_{i<m}\overline{(g_i-1)_+}$.}{ i<m(gi-1)+. }}
For each pair $z$, put
\[
 R_z=\sum_{f\in\Phi_0:\,z\in E_f}\omega_B(E_f\setminus\{z\}).
\]
If $f\in\Phi_i$ and $z\in E_f\cap O(i)$, then by \eqref{eq:boundweight},
$u^{a_i(f)-1}\le\omega_B(E_f\setminus\{z\})$.
Since $\Phi_i\subseteq\Phi_0$, summing over $f$ gives $g_i(z)\le R_z$.
By Table~\ref{tab:params},
\[
 \begin{aligned}
 \sum_{i<m}\overline{(g_i-1)_+}
 &=\sum_{i<m}\frac2{Q(i)}\sum_{z\in O(i)}(g_i(z)-1)_+\\
 &\le\left(\sum_{i<m}\frac2{Q(i)}\right)\sum_z(R_z-1)_+ \le\pt\sum_z(R_z-1)_+.
 \end{aligned}
\]

We now bound the last sum. Since every summand of $R_z$ lies in $[0,1]$,
the diagonal terms in $R_z^2$ sum to at most $R_z$. If $R_z\ge1$,
the off-diagonal terms therefore sum to at least $R_z^2-R_z\ge R_z-1$.
If $R_z<1$, then $(R_z-1)_+=0$. In either case,
\[
 (R_z-1)_+
 \le\sum_{f,g\in\Phi_0:\,f\ne g,\,z\in E_f\cap E_g}
    \omega_B(E_f\setminus\{z\})\omega_B(E_g\setminus\{z\}).
\]
For $z\in E_f\cap E_g$, we have $\pt\le\omega_B(\{z\})$.
Applying \eqref{eq:omega} twice gives
\[
 \pt\,\omega_B(E_f\setminus\{z\})\omega_B(E_g\setminus\{z\})
 \le\omega_B(E_f\cup E_g)=\omega_B(H_f\cup H_g).
\]
For each ordered pair $(f,g)$ with $f\ne g$ and $E_f\cap E_g\ne\varnothing$,
the intersection $H_f\cap H_g$ contains $x_*$ and both ends of a common
edge in $[n]$. Since $V_{H_f}\ne V_{H_g}$, this intersection is proper in
$H_g$. Thus $(H_f,H_g)\in\mathcal J$.
Since each such ordered pair occurs $|E_f\cap E_g|\le e_H-d$ times,
interchanging the order of summation gives
\begin{equation}\label{eq:excess}
 \begin{aligned}
 \pt\sum_z(R_z-1)_+
 &\le\sum_{f,g\in\Phi_0:\,f\ne g}
       |E_f\cap E_g|\,\omega_B(H_f\cup H_g)\\
 &\le(e_H-d)\sum_{\mathbf J\in\mathcal J}\omega_B(\Gamma_\ell)\le(e_H-d)R(B).
 \end{aligned}
\end{equation}
Consequently, $\sum_{i<m}\overline{(g_i-1)_+}\le(e_H-d)R(B)$.

\subsubsection{Estimation of \texorpdfstring{$\sum_{i<m}Z_i$.}{ i<mZi. }}
\label{sec:errors-last}
We estimate the two sums on the right-hand side of \eqref{eq:two} separately.
For each $f\in\Phi_i\setminus\Phi_{i+1}$, choose a pair $z\in E_f$
closed by $e$, taking $z\in C_i^L(e)$ if $f\in\Phi_i^{(1)}$.
Since $z\notin E(i+1)$ and $z\notin B$, applying \eqref{eq:boundweight}
to $E_f\setminus\{z\}$ gives
$u^{a_{i+1}(f)} \le u\omega_B(E_f\setminus\{z\}) \le\omega_B(E_f)$.

Suppose that $f\in\Phi_i^{(1)}$ and $e\in E_f$. Let $J$ be the image
of the fixed witness for $(e,z)$. Since $z\in C_i^L(e)$, we have
$E_J\setminus\{z\}\subseteq B$. Hence
$(1-u)u^{a_{i+1}(f)} \le\omega_B(E_f)=\omega_B(H_f\cup J)$.
The intersection $H_f\cap J$ contains the two distinct edges $e,z$
and hence at least three vertices. Since $x_*\notin V_J$ and
$v_J=v_{H_f}$, it is a proper subgraph of $J$. Thus $(H_f,J)\in\mathcal J$.
Since $H_f$ determines $f$ and $f$ becomes inactive at most once,
\eqref{eq:R} gives
\[
 \sum_{i<m}(1-u_{i+1})\sum_{f\in\Phi_i^{(1)}:\,e_{i+1}\in E_f}u_{i+1}^{a_{i+1}(f)}
 \le\sum_{\mathbf J\in\mathcal J}\omega_B(\Gamma_\ell)\le R(B).
\]

Suppose that $f\in\Phi_i^{(2)}$. Then the chosen pair $z$ does not
belong to $C_i^L(e)$. By the observation at the beginning of
Section~\ref{sec:errors}, $D_b(i)$ counts $z$ for some $b\in L$.
Thus at most $\sum_{b\in L}D_b(i)$ distinct pairs $z$ are chosen
at step $i+1$.
For each such $z$, the total contribution of the injections for which
$z$ was chosen is at most
\[
 u\sum_{f\in\Phi_0:\,z\in E_f}\omega_B(E_f\setminus\{z\})
 =uR_z\le u+\pt(R_z-1)_+.
\]

Since each pair closes at most once, the term $\pt(R_z-1)_+$ occurs
at most once for each $z$. Summing over all steps and using
Table~\ref{tab:params}, \eqref{eq:excess} and Lemma~\ref{lem:De},
we obtain
\[
 \begin{aligned}
 \sum_{i<m}\sum_{f\in\Phi_i^{(2)}}u_{i+1}^{a_{i+1}(f)}
 &\le\sum_{i<m}u_{i+1}\sum_{b\in L}D_b(i)+\pt\sum_z(R_z-1)_+\\
 &\le p\tm\sum_{b\in L}\sum_{i<m}\frac{D_b(i)}{q_i}+(e_H-d)R(B)\\
 &\le c_H\mu^{e_H-1}|L|\log n+(e_H-d)R(B).
 \end{aligned}
\]
Adding the two bounds gives
$\sum_{i<m} Z_i\le(e_H-d+1)R(B)+c_H\mu^{e_H-1}|L|\log n$.

Combining the estimates in Sections~\ref{sec:errors-first}--\ref{sec:errors-last},
we obtain
\[
 X_m+\sum_{i<m}\left(Z_i+y_i(e_{i+1})^2+\overline{(g_i-1)_+}\right)
 \le [2(e_H-d)+2]R(B)+c_H\mu^{e_H-1}|L|\log n.
\]
This proves \eqref{eq:errors} with $c_2=2(e_H-d)+2+c_H\mu^{e_H-1}$.

On $\mathcal A$, we have $R(B)\le k$ and $|L|\le c_Lk$.
By \eqref{eq:initial}, \eqref{eq:lower} and \eqref{eq:errors},
\[
 \begin{aligned}
 \log M_m
 &\ge X_0-c_2\bigl(R(B)+|L|\log n\bigr)\\
 &\ge c_1c_0^{d-1}\mu^{e_H-d}k\log n-c_2(k+c_Lk\log n)\\
 &\ge\bigl(c_1c_0^{d-1}\mu^{e_H-d}-c_2(1+c_L)\bigr)k\log n.
 \end{aligned}
\]
Since $d\ge2$ and $c_1,c_2,c_L,\mu$ are independent of $c_0$,
we may choose $c_0$ sufficiently large so that
${\log M_m\ge(2c_L+5)k\log n}$.
This completes the proof of Theorem~\ref{thm:max}.\hfill$\square$

\section{Proof of Theorem~\ref{thm:ind}}\label{sec:ind}

The lower bound on $\alpha(G)$ follows from Theorem~\ref{thm:max} and
the following lemma of Davies et al. For the upper bound, as in
Section~\ref{sec:proof}, we construct a positive martingale, this time
by considering the pairs between two disjoint vertex sets. We use it to
show that, with high probability, every two disjoint $r$-sets are joined
by an edge of $G(m)$, where $r$ is specified below. This gives
$\alpha(G)<2r$.

\begin{lemma}\label{lem:ind-degree}
\textup{(Davies, Dhawan, Methuku, Nguyen and Seo~\cite[Corollary~1.6]{DDMNS})}
There exists an absolute constant $\kappa>0$ such that, for every
integer $\ell\ge4$ and every $K_\ell$-free graph $J$,
\[
 \alpha(J)\ge\frac{\kappa}{\ell}\sum_{v\in V_J}
             \frac{\log(d_J(v)+2)}{d_J(v)+1}.
\]
\end{lemma}

Since $G$ is $H$-free, it is $K_\ell$-free for $\ell=\max\{4,v_H\}$.
By the proof of Theorem~\ref{thm:max}, with high probability
$\Delta(G)\le k-1$. Since $\log(t+2)/(t+1)$ is decreasing for $t\ge0$,
Lemma~\ref{lem:ind-degree} gives
$\alpha(G)\ge\frac{\kappa n\log(k+1)}{\ell k}$.
By \eqref{eq:strict} and Table~\ref{tab:params}, $\log k=\Theta_H(\log n)$.
Hence
\[
 \alpha(G)=\Omega_H\left(n^{\frac{v_H-2}{e_H-1}}
                 (\log n)^{\frac{e_H-2}{e_H-1}}\right).
\]

We now turn to the upper bound. Let $A=A(H)$ be a sufficiently large
constant and put $r=\left\lceil\frac{A\log n}{p\tm}\right\rceil=\Theta_H(n\log n/k)$.
Since $G(m)\subseteq G$, any independent $2r$-set in $G$ could be split
into two $r$-sets with no edge of $G(m)$ between them.

Fix any two disjoint $r$-sets $U_1,U_2\subseteq[n]$ and put $\thickmuskip=3mu S=\{xy:x\in U_1,\ y\in U_2\}$.
For a set $D$ of pairs, let
\[
 \mathcal A_D=\HH\cap\{S\cap E(m)=\varnothing,\ D\subseteq E(m)\},
\]
where $\HH$ is the event defined in Section~\ref{sec:proof}.
Since $\Pr(\HH^c)=o(1)$ and there are at most $n^{2r}$ choices of
$U_1,U_2$, it suffices to prove that $\Pr(\mathcal A_\varnothing)\le n^{-3r}$.

Suppose to the contrary, we assume that $\Pr(\mathcal A_\varnothing)>n^{-3r}$.
As in the proof of Lemma~\ref{lem:delete}, choose a fixed set $L$ maximizing
$\Pr(\mathcal A_D)/p_*^{|D|}$ over all $D\subseteq\binom{[n]}2$.
Comparing $L$ with $\varnothing$ and using $\HH\subseteq\Om_m$,
\eqref{eq:fixed} and Table~\ref{tab:params}, we obtain
\[
 n^{-3r}<\Pr(\mathcal A_\varnothing)
 \le\frac{\Pr(\mathcal A_L)}{p_*^{|L|}}
 \le\left(\frac{\pt}{p_*}\right)^{|L|}
 \le n^{-\sigma|L|/(2e_H)}.
\]
Thus $|L|<6e_Hr/\sigma<c_Lr$. Since $p_*>1/n$, we have
$\Pr(\mathcal A_L)\ge p_*^{|L|}\Pr(\mathcal A_\varnothing) >n^{-(c_L+3)r}$.
\mbox{In particular, $L\cap S=\varnothing$.}

For any set $T$ of pairs disjoint from $L$, the choice of $L$ gives
\[
 \frac{\Pr(\mathcal A_{L\cup T})}{p_*^{|L|+|T|}} \le\frac{\Pr(\mathcal A_L)}{p_*^{|L|}}.
\]
Since ${\mathcal A_{L\cup T}=\mathcal A_L\cap\{T\subseteq E(m)\}}$,
it follows that
\[
 \Pr(T\subseteq E(m)\setminus L\mid\mathcal A_L) =\frac{\Pr(\mathcal A_{L\cup T})}{\Pr(\mathcal A_L)} \le p_*^{|T|}.
\]
If $T\cap L\ne\varnothing$, the conditional probability is zero.
Thus, for every set $T$ of pairs,
\begin{equation}\label{eq:ind-cond}
 \Pr(T\subseteq E(m)\setminus L\mid\mathcal A_L)\le p_*^{|T|}.
\end{equation}

In the construction of Section~\ref{sec:martingale}, take $\Phi_0=S$
and $E_z=\{z\}$ for $z\in S$. Since the bound $|L|\le c_Lk$ was used
only in \eqref{eq:initial}, the argument leading to \eqref{eq:lower}
applies to any fixed $L$. In this case,
\[
 X_i=|S\cap E(i)|+u_i|S\cap O(i)|,\qquad
 g_i(e)=\ind_{\{e\in S\}},\qquad
 y_i(e)=u_{i+1}|S\cap C_i^L(e)|.
\]
In particular, $g_i(e)\le1$ for every $e\in O(i)$.
Hence, by \eqref{eq:lower}, on $\mathcal A_L$ we have
\[
 X_0\le\log M_m+X_m+
 \sum_{i<m}\left(Z_i+\tfrac12 y_i(e_{i+1})^2\right).
\]
Since $L$ is fixed, $(M_i)$ is a positive martingale with $M_0=1$.

Thus ${\Pr(\mathcal A_L)\E[M_m\mid\mathcal A_L] =\E[M_m\ind_{\mathcal A_L}]\le\E M_m=1}$.
By Jensen's inequality and the lower bound on $\Pr(\mathcal A_L)$,
\[
 \E[\log M_m\mid\mathcal A_L]
 \le\log\E[M_m\mid\mathcal A_L]
 \le\log\frac1{\Pr(\mathcal A_L)}<(c_L+3)r\log n.
\]
Taking conditional expectations in the above bound on $X_0$, we obtain
\begin{equation}\label{eq:ind-main}
 X_0\le(c_L+3)r\log n+
 \E\left[X_m+\sum_{i<m}\left(Z_i+\tfrac12 y_i(e_{i+1})^2\right)
          \,\middle|\,\mathcal A_L\right].
\end{equation}

We first estimate $X_0$ and $X_m$. Since all pairs in $S$ are initially
open and none is selected on $\mathcal A_L$, Table~\ref{tab:params} gives
\[
 X_0=r^2u_0\ge\tfrac19r^2p\tm\ge\tfrac A9r\log n
 \quad\text{and}\quad X_m=u_m|S\cap O(m)|\le r^2\pt^{\,2}=o(r),
\]
where the last equality follows from $rp=n^{o(1)}$ and
$r\pt^{\,2}=(rp)pn^{4\zeta}=o(1)$ by \eqref{eq:strict}.

We next estimate $\sum_{i<m}Z_i$. Since each $E_z$ consists of a single
pair, the first sum in \eqref{eq:two} vanishes. By the observation at the
beginning of Section~\ref{sec:errors}, each pair in $S$ closed by
$e_{i+1}$ outside $C_i^L(e_{i+1})$ is counted by $D_b(i)$ for some $b\in L$.
Hence, by Table~\ref{tab:params} and Lemma~\ref{lem:De},
\[
 \begin{aligned}
 \sum_{i<m}Z_i
 &\le\sum_{i<m}u_{i+1}\sum_{b\in L}D_b(i)
 \le p\tm\sum_{b\in L}\sum_{i<m}\frac{D_b(i)}{q_i}\\
 &\le c_H t_{\max}^{e_H-1}|L|\le c_H\mu^{e_H-1}c_Lr\log n.
 \end{aligned}
\]

It remains to estimate the conditional expectation of
$\sum_{i<m}y_i(e_{i+1})^2$. Write $e=e_{i+1}$. Expanding the square,
we have $y_i(e)^2=u_{i+1}^2\sum_{z,z'\in S\cap C_i^L(e)}1$.
Since each pair closes at most once, the diagonal terms contribute
at most $r^2\pt^{\,2}=o(r)$.

For $z\ne z'$, choose witnesses for $(e,z)$ and $(e,z')$ in
$E(i)\setminus L$, with images $J$ and $J'$, respectively.
Put $\Gamma=J\cup J'$. Since $e\notin L$ and $e$ is selected at step
$i+1$, we have
$E_\Gamma\setminus\{z,z'\} \subseteq E(i+1)\setminus L\subseteq E(m)\setminus L$.
For fixed $J,J',e,z,z'$, a contribution is possible only at the step
at which $e$ is selected. Thus, by \eqref{eq:ind-cond} and
Table~\ref{tab:params}, the conditional expectation of its total
contribution is at most
\[
 \pt^{\,2}\Pr(E_\Gamma\setminus\{z,z'\}\subseteq E(m)\setminus L
              \mid\mathcal A_L)
 \le\pt^{\,2}p_*^{e_\Gamma-2}\le p_*^{e_\Gamma}.
\]
There are $O_H(1)$ ways to identify the vertices of $J,J'$ and mark
$e,z,z'$. Since $z$ and $z'$ are distinct pairs in $S$, at least three
of their endpoints lie in $U_1\cup U_2$. For each such choice, there are
therefore $O_H(r^3n^{v_\Gamma-3})$ choices for the vertex images.
Put $I=J\cap J'$. Since $e\in E_I$, by \eqref{eq:strict} and the remark
following it,
\[
 n^{v_\Gamma}p^{e_\Gamma}
 =n^{v_H}p^{e_H}n^{v_H-v_I}p^{e_H-e_I}
 \le n^{v_H}p^{e_H}=n^2p.
\]
Moreover, since $e_\Gamma\le2e_H$, Table~\ref{tab:params} gives
$p_*^{e_\Gamma}=p^{e_\Gamma}n^{\sigma e_\Gamma/e_H} \le p^{e_\Gamma}n^{2\sigma}$.
Summing over all choices of $J,J',e,z,z'$, we obtain
\[
 \E\left[\sum_{i<m}y_i(e_{i+1})^2\,\middle|\,\mathcal A_L\right]
 \le r^2\pt^{\,2}+O_H\left((r/n)^3n^2p\,n^{2\sigma}\right)=o(r).
\]

Substituting these estimates into \eqref{eq:ind-main}, we obtain
\[
 \frac A9r\log n
 \le(c_L+3)r\log n+c_H\mu^{e_H-1}c_Lr\log n+o(r).
\]
Then
$\frac A9\le c_L+3+c_H\mu^{e_H-1}c_L+o(1)$,
a contradiction for sufficiently large $A$.
This completes the proof of Theorem~\ref{thm:ind}.\hfill$\square$

\section{Ramsey numbers}\label{sec:ramsey}

\begin{corollary}\label{cor:ram-clique}
Let $2\le r<\ell$ be fixed integers such that $\ell\ge r^2-3r+3$.
Then there exists a constant $c=c(r,\ell)>0$ such that, for all
sufficiently large $t$,
\[
 R(K_{r,\ell},K_t)\ge
 c\left(\frac{t}{\log t}\right)^{\frac{r\ell-1}{r+\ell-2}}
 (\log t)^{\frac{1}{r+\ell-2}}.
\]
\end{corollary}

\begin{proof}
Let $H=K_{r,\ell}$. We can verify that $H$ is strictly $2$-balanced directly.
Put
$D=\frac{r\ell-1}{r+\ell-2}$, ${\delta=\frac{1}{r+\ell-2}}$,
and let $n=\Bigl\lfloor c\bigl(\frac{t}{\log t}\bigr)^D(\log t)^\delta\Bigr\rfloor$,
where $c>0$ is a sufficiently small~constant.
\hypertarget{ram-scale}{}Since $\log n\sim D\log t$ and $\delta/D=1/(r\ell-1)$, we have
$n^{1/D}(\log n)^{1-1/(r\ell-1)}\sim c^{1/D}D^{1-1/(r\ell-1)}t$.
By Theorem~\ref{thm:ind}, with high probability,
$\alpha(G)\le C_Hn^{1/D}(\log n)^{1-1/(r\ell-1)}<t$.
Since $G$ is $H$-free, we have $R(H,K_t)>n$,
as~required.
\end{proof}

\begin{corollary}\label{cor:ram-bip}
There is a constant $c>0$ such that, for all sufficiently large $t$,
\[
 \begin{aligned}
 2\br(K_{2,3},K_{t,t})&\ge R(K_{2,3},K_{t,t})
                        \ge c\,\frac{t^{5/3}}{(\log t)^{4/3}},\\
 2\br(K_{3,3},K_{t,t})&\ge R(K_{3,3},K_{t,t})
                        \ge c\,\frac{t^2}{(\log t)^{7/4}} .
 \end{aligned}
\]
\end{corollary}

\begin{proof}
Use the notation in the proof of Corollary~\ref{cor:ram-clique} with
$\ell=3$ and $r\in\{2,3\}$. For the constant $A$ chosen in
Section~\ref{sec:ind}, Table~\ref{tab:params} and the
\hyperlink{ram-scale}{estimate above} give
$\frac{A\log n}{p\tm}=\frac{A}{\mu}n^{1/D}(\log n)^{1-1/(3r-1)}\le t$
for sufficiently small $c>0$ and all large $t$.
By the proof of Theorem~\ref{thm:ind}, there exists an $H$-free graph
$G(m)$ in which every two disjoint $t$-sets are joined by an edge.
Thus its complement is $K_{t,t}$-free, giving $R(H,K_{t,t})>n$.
Substituting $r=2$ and $r=3$ gives the desired lower bounds. Finally,
restricting a red-blue colouring of $K_{2N}$ to a spanning $K_{N,N}$ gives
$R(H,K_{t,t})\le2\br(H,K_{t,t})$.
This~completes~the~proof.
\end{proof}

\section*{Declaration of AI use}
The author acknowledges the use of AI tools in the preparation of this work.
ChatGPT was used to assist with the development of certain mathematical proofs
and the drafting of the manuscript.

\end{document}